\documentclass[11pt]{article}
\usepackage[margin=1in]{geometry}
\usepackage{amsmath,amssymb,amsthm,bm}
\usepackage[hidelinks]{hyperref}
\newtheorem{assumption}{Assumption}[section]
\newtheorem{theorem}{Theorem}[section]
\newtheorem{corollary}[theorem]{Corollary}
\newtheorem{proposition}[theorem]{Proposition}
\newtheorem{lemma}[theorem]{Lemma}
\theoremstyle{remark}
\newtheorem{remark}[theorem]{Remark}
\newcommand{\E}{\mathbb E}
\newcommand{\Prb}{\mathbb P}
\newcommand{\R}{\mathbb R}
\newcommand{\F}{\mathcal F}
\newcommand{\dc}{d_{\mathrm C}}
\newcommand{\tr}{\operatorname{tr}}
\newcommand{\dist}{\operatorname{dist}}
\newcommand{\ind}{\mathbf 1}
\newcommand{\norm}[1]{\lVert #1\rVert_2}
\newcommand{\ip}[2]{\langle #1,#2\rangle}
\newcommand{\bd}{\mathcal B}
\newcommand{\Id}{\bm{I}_d}
\newcommand{\cA}{\mathcal A_d}
\newcommand{\T}{^{\top}}
\allowdisplaybreaks[1]
\title{Berry--Esseen bounds for multivariate martingale difference
sequences in the convex distance}
\author{Weichen Wu}
\date{}
\begin{document}
\maketitle
\begin{abstract}
We derive a Berry--Esseen bound over convex sets for finite martingale
difference sequences in $\R^d$ with deterministic terminal predictable
quadratic variation. Under a conditional third moment assumption with parameter
$M$ and identity covariance normalization, the bound is of order
$Md^{5/4}n^{-1/2}\log^3(en)$. The individual conditional covariance
matrices may be singular. We give a two-dimensional example for which
the corresponding scalar moment condition holds with a universal
constant and the convex distance is bounded below by a constant times
$n^{-1/6}$. The same example shows that the power of $M$ cannot be
reduced at the $n^{-1/2}$ rate, even up to logarithmic factors.
\end{abstract}

\section{Introduction}
Let $\{\bm{X}_k,\F_k\}_{k=1}^n$ be a martingale difference sequence in
$\R^d$ with finite third moments. Write $\E_{k-1}$ for expectation
conditional on $\F_{k-1}$ and let
$\bm{V}_k=\E_{k-1}[\bm{X}_k\bm{X}_k\T]$.
We study the Gaussian approximation of $n^{-1/2}\sum_{k=1}^n\bm{X}_k$
in the convex distance
\[
 \dc(\bm{X},\bm{Y})=
 \sup_{A\in\cA}|\Prb(\bm{X}\in A)-\Prb(\bm{Y}\in A)|,
\]
where $\cA$ denotes the collection of convex Borel subsets of $\R^d$.
Throughout, $\bm{Z}\sim N(\bm{0},\Id)$ and $\lesssim$ denotes an
inequality up to a universal multiplicative constant.

\begin{assumption}\label{as:q}
Almost surely,
\begin{equation}\label{eq:q}
 \sum_{k=1}^n\bm{V}_k=n\Id.
\end{equation}
\end{assumption}
\begin{assumption}\label{as:m}
For some $M>0$ and all $k\in\{1,\ldots,n\}$, almost surely,
\begin{equation}\label{eq:m}
 \E_{k-1}[\norm{\bm{X}_k}\bm{X}_k\bm{X}_k\T]\preceq M\bm{V}_k.
\end{equation}
\end{assumption}
Equivalently, for every $\bm{A}\in\R^{d\times d}$,
\[
 \E_{k-1}[\norm{\bm{A}\bm{X}_k}^2\norm{\bm{X}_k}]
 \le M\E_{k-1}\norm{\bm{A}\bm{X}_k}^2.
\]
Indeed, one direction follows by taking the trace after multiplication
by $\bm{A}\T\bm{A}$ and the converse follows by considering matrices
with a single nonzero row. The condition is satisfied if
$\norm{\bm{X}_k}\le M$ almost surely.

In dimension one, Bolthausen~\cite{bothausen1982convergence} obtained a rate of order
$n^{-1/2}\log n$ for bounded martingale differences. Under
\eqref{eq:q} and \eqref{eq:m}, the same rate for fixed $M$ follows
from Fan~\cite[Theorem 2.1]{Fan2019Exact}. For independent random vectors,
the inequality of Rai\v{c}~\cite[Theorem 1.1]{Rai2019} gives
\[
 \dc\left(n^{-1/2}\sum_{k=1}^n\bm{X}_k,\bm{Z}\right)
 \lesssim \frac{d^{1/4}}{n^{3/2}}\sum_{k=1}^n\E\norm{\bm{X}_k}^3
 \lesssim \frac{Md^{5/4}}{\sqrt n}.
\]
The recent preprint of Ling~\cite{ling}
gives a bound without the factor $d^{1/4}$ multiplying the sum of
third moments for independent summands. See also Zhilova~\cite{zhilova}.

For martingale differences, Wu, Wei and Rinaldo~\cite[Corollary 3.4]{wu2025uncertainty}
used \eqref{eq:m} to control the 1-Wasserstein distance. A direct
conversion to the convex distance by smoothing yields a rate of order
$n^{-1/4}$ up to logarithmic factors for fixed $d$ and $M$.
Fang, Koike and Su~\cite{fks} study the $p$-Wasserstein distance.
Gaussian approximations over rectangles are given in
Wu et al.~\cite{wu} and Su and Sun~\cite{ss}.

We bound the convex distance uniformly over partial sums stopped at
arbitrary stopping times and supplemented with a Gaussian vector
having the remaining conditional covariance. This allows us to
estimate the probability of a neighborhood of the boundary of a
convex set at a predictable index. We use the log-determinant
summation in~\cite{wu2025uncertainty} and the integration argument
of~\cite[Lemma 3.2]{ss} to sum the resulting bounds.

\section{Main results}
\begin{theorem}\label{th:main}
Under Assumptions~\ref{as:q} and~\ref{as:m},
\begin{equation}\label{eq:main}
 \dc\left(\frac{1}{\sqrt n}\sum_{k=1}^n\bm{X}_k,\bm{Z}\right)
 \lesssim \frac{Md^{5/4}\log^3(en)}{\sqrt n}.
\end{equation}
\end{theorem}
Theorem~\ref{th:main} does not require a lower bound on the smallest
eigenvalue of any $\bm{V}_k$. By conditional Jensen's inequality,
$\tr(\bm{V}_k)\le M^2$, whence $M\ge\sqrt d$. When $M$ is of order
$\sqrt d$, the right hand side of \eqref{eq:main} is of order
$d^{7/4}n^{-1/2}\log^3(en)$.

\begin{corollary}\label{cor:general}
Suppose $\sum_{k=1}^n\bm{V}_k=n\bm{\Sigma}$ almost surely for a
deterministic $\bm{\Sigma}\succ\bm{0}$ and \eqref{eq:m} holds. Then
\[
 \dc\left(n^{-1/2}\sum_{k=1}^n\bm{X}_k,\bm{\Sigma}^{1/2}\bm{Z}\right)
 \lesssim \frac{Md^{5/4}\log^3(en)}
 {\sqrt{n\lambda_{\min}(\bm{\Sigma})}}.
\]
\end{corollary}
\begin{proof}
Apply Theorem~\ref{th:main} to $\bm{\Sigma}^{-1/2}\bm{X}_k$.
The moment parameter is at most $M/\sqrt{\lambda_{\min}(\bm{\Sigma})}$
by congruence in \eqref{eq:m}. The convex distance is invariant under
invertible linear transformations.
\end{proof}

Taking traces in \eqref{eq:m} yields
\begin{equation}\label{eq:weak}
 \E_{k-1}\norm{\bm{X}_k}^3\le M\E_{k-1}\norm{\bm{X}_k}^2.
\end{equation}
The following result shows that \eqref{eq:weak} alone does not suffice
for \eqref{eq:main}, even when all conditional covariance matrices
are deterministic.
\begin{proposition}\label{pr:ex}
For every sufficiently large even $n$ there exists a martingale
difference sequence in $\R^2$ satisfying \eqref{eq:q} and
\eqref{eq:weak} with a universal $M$ such that
\[
 \dc\left(n^{-1/2}\sum_{k=1}^n\bm{X}_k,\bm{Z}\right)
 \gtrsim n^{-1/6}.
\]
\end{proposition}

\section{Proof of Theorem~\ref{th:main}}
Put $b=M/\sqrt n$, $L=\log(en)$, and let
\[
 \bm{\xi}_k=\bm{X}_k/\sqrt n,\quad
 \bm{C}_k=\bm{V}_k/n,\quad
 \bm{S}_k=\sum_{i=1}^k\bm{\xi}_i,\quad
 \bm{P}_k=\sum_{i=1}^k\bm{C}_i,
\]
with empty sums equal to zero. We have $\bm{P}_n=\Id$ and
\begin{equation}\label{eq:norm}
 \E_{k-1}[\norm{\bm{\xi}_k}\bm{\xi}_k\bm{\xi}_k\T]\preceq b\bm{C}_k,
 \qquad \tr(\bm{C}_k)\le b^2,\qquad b^2\ge d/n .
\end{equation}
All auxiliary standard Gaussian vectors below are independent of the
filtration and of one another unless specified otherwise.

\subsection{Stopped sums and covariance weights}
For a stopping time $\tau$ taking values in $\{0,\ldots,n\}$, let
\begin{equation}\label{eq:delta}
 \bm{W}_\tau=\bm{S}_\tau+(\Id-\bm{P}_\tau)^{1/2}\bm{Z}',
 \qquad \Delta=\sup_\tau\dc(\bm{W}_\tau,\bm{Z}).
\end{equation}
It suffices to bound $\Delta$, since $\bm{W}_n=\bm{S}_n$. Define
\[
 \bm{U}_k=\Id-\bm{P}_k+b^2\Id,\quad 0\le k\le n,\qquad
 w_k=\tr(\bm{U}_k^{-1}\bm{C}_k),\quad 1\le k\le n.
\]
Both $\bm{U}_k$ and $w_k$ are $\F_{k-1}$-measurable for $k\ge1$.
We call $\sigma$ predictable if it takes values in $\{1,\ldots,n\}$
and $\{\sigma=k\}\in\F_{k-1}$ for each $k$.

\begin{lemma}\label{lem:sum}
Almost surely, $\sum_{k=1}^n w_k\lesssim dL$. For any nonnegative
random variables $K_1,\ldots,K_n$,
\begin{equation}\label{eq:sum}
 \E\sum_{k=1}^n w_kK_k\lesssim dL\sup_\sigma\E K_\sigma,
\end{equation}
where the supremum is over predictable indices.
\end{lemma}
\begin{proof}
By \eqref{eq:norm}, $\bm{C}_k\preceq b^2\Id\preceq\bm{U}_k$.
Applying $x\le2\log(1+x)$ to the eigenvalues of
$\bm{U}_k^{-1/2}\bm{C}_k\bm{U}_k^{-1/2}$ gives
\[
 w_k\le2\log\frac{\det\bm{U}_{k-1}}{\det\bm{U}_k},
 \qquad \sum_{k=1}^n w_k\le 2d\log(1+b^{-2})=:D\lesssim dL .
\]
For $0<t\le D$, take $\sigma(t)$ to be the first $k$ such that
$\sum_{i=1}^k w_i\ge t$, with value $n$ if the level is never reached.
This index is predictable and
$\sum_k w_kK_k\le\int_0^D K_{\sigma(t)}\,dt$.
Taking expectations proves \eqref{eq:sum}.
\end{proof}

\subsection{Concentration at a predictable index}
For a closed convex set $A$ and $r>0$, let
\[
 A^r=\{\bm{x}:\dist(\bm{x},A)\le r\},\qquad
 A^{-r}=\{\bm{x}:\dist(\bm{x},A^c)>r\},\qquad
 \bd_r(A)=A^r\setminus A^{-r}.
\]
We use the convention $\dist(\bm{x},\varnothing)=\infty$.
By Rai\v{c}~\cite[Proposition 1.1 and Theorem 1.2]{Rai2019},
$\Prb(\bm Z\in\bd_r(A))\lesssim d^{1/4}r$. For the strict inequality
in the definition of $A^{-r}$, apply the inner bound at radius $s>r$
and let $s\downarrow r$. Since both parallel sets are convex,
\begin{equation}\label{eq:anti}
 \Prb(\bm{Y}\in\bd_r(A))\lesssim d^{1/4}r+\dc(\bm{Y},\bm{Z}),
\end{equation}
where the two probability differences contribute at most
$2\dc(\bm Y,\bm Z)$. It suffices throughout to bound
the discrepancy over closed convex sets, by inner regularity and
taking the convex hull of a compact subset of a convex set.

Let $\Prb_{\bm{Z}}$ denote integration over $\bm{Z}$ only, and set
\[
 K_k(r)=\Prb_{\bm{Z}}\{\bm{S}_{k-1}+\bm{U}_k^{1/2}\bm{Z}\in\bd_r(A)\}.
\]
\begin{lemma}\label{lem:boundary}
For $r\ge c_0b(\sqrt d+\sqrt L)$ and a sufficiently large universal
$c_0$,
\begin{equation}\label{eq:boundary}
 \sup_\sigma\E K_\sigma(r)\lesssim d^{1/4}r+\Delta+n^{-10}.
\end{equation}
\end{lemma}
\begin{proof}
For predictable $\sigma$, $\sigma-1$ is a stopping time. Since
$\bm{U}_\sigma=\Id-\bm{P}_{\sigma-1}+b^2\Id-\bm{C}_\sigma$ and both
summands are positive semidefinite, conditioning on $\F_n$ gives
\[
 \E K_\sigma(r)=
 \Prb\{\bm{W}_{\sigma-1}+
 (b^2\Id-\bm{C}_\sigma)^{1/2}\bm{Z}''\in\bd_r(A)\}.
\]
The norm of the added vector is bounded by $b\norm{\bm{Z}''}$,
which exceeds $r$ with probability at most $n^{-10}$ by Gaussian
concentration. Apply \eqref{eq:anti} to $\bm{W}_{\sigma-1}$ with
radius $2r$ and use \eqref{eq:delta}.
\end{proof}

\subsection{A bound on the Taylor remainder}
Fix $\epsilon$ such that
\begin{equation}\label{eq:eps}
 c_0b(\sqrt d+\sqrt L)\le\epsilon\le1.
\end{equation}
We specify $\epsilon$ at the end of the proof. For a closed convex set
$A$, define
\[
 h(\bm{x})=h_{A,\epsilon}(\bm{x})=
 (1-\epsilon^{-1}\dist(\bm{x},A))_+,\qquad
 F_k(\bm{x})=\E_{\bm{Z}} h(\bm{x}+\bm{U}_k^{1/2}\bm{Z}).
\]
Write $D_{\bm v}$ for the directional derivative along $\bm{v}$ and put
\[
 R_F(\bm{x},\bm{v})=F(\bm{x}+\bm{v})-F(\bm{x})
 -D_{\bm v}F(\bm{x})-\tfrac12 D_{\bm v}^2F(\bm{x}).
\]
Let $\bm{\zeta}_k=\bm{C}_k^{1/2}\bm{Z}_k$ and $r_j=2^j\epsilon$ for
$j\ge0$.

\begin{lemma}\label{lem:local}
For $\bm{v}=\bm{\xi}_k$ or $\bm{v}=\bm{\zeta}_k$,
\begin{equation}\label{eq:local}
 \E_{k-1}|R_{F_k}(\bm{S}_{k-1},\bm{v})|
 \lesssim bw_k\sum_{j\ge0}\frac{LK_k(2r_j)+n^{-10}}{r_j}.
\end{equation}
\end{lemma}
\begin{proof}
Fix $\bm{x},\bm{v}$ and $\bm{U}\succ\bm{0}$ and write
$F(\bm{x})=\E_{\bm{Z}}h(\bm{x}+\bm{U}^{1/2}\bm{Z})$. We may assume
$\bm{v}\ne\bm{0}$. Let
\[
 q=\bm{v}\T\bm{U}^{-1}\bm{v},\qquad
 \bm{\theta}=q^{-1/2}\bm{U}^{-1/2}\bm{v},\qquad
 \bm{Y}=\bm{x}+\bm{U}^{1/2}\bm{Z}.
\]
Differentiating the Gaussian density twice yields
\[
 D_{\bm v}^2 F(\bm{x})
 =q\E_{\bm{Z}}\big[(\ip{\bm{\theta}}{\bm{Z}}^2-1)h(\bm{Y})\big].
\]
By Taylor's formula,
\begin{align*}
 R_F(\bm{x},\bm{v})
 &=\int_0^1(1-t)\{D_{\bm v}^2 F(\bm{x}+t\bm{v})
                      -D_{\bm v}^2 F(\bm{x})\}\,dt\\
 &=q\int_0^1(1-t)\E_{\bm{Z}}\big[
 (\ip{\bm{\theta}}{\bm{Z}}^2-1)
 \{h(\bm{Y}+t\bm{v})-h(\bm{Y})\}\big]\,dt .
\end{align*}
For $0\le t\le1$,
\[
 |h(\bm{Y}+t\bm{v})-h(\bm{Y})|
 \le \min\{1,\norm{\bm{v}}/\epsilon\}
 \ind\{\bm{Y}\in\bd_{\epsilon+\norm{\bm{v}}}(A)\}.
\]
Indeed, outside this layer both function values are zero or both
are one. For any event $E$, truncation at
$|\ip{\bm{\theta}}{\bm{Z}}|=\sqrt{48L}$ and the standard normal tail
bound give
\[
 \E_{\bm{Z}}[|\ip{\bm{\theta}}{\bm{Z}}^2-1|\ind_E]
 \lesssim L\Prb_{\bm{Z}}(E)+n^{-10}.
\]
Partition $\R^d$ into $D_0=\{\bm{v}:\norm{\bm{v}}\le\epsilon\}$
and $D_j=\{\bm{v}:r_{j-1}<\norm{\bm{v}}\le r_j\}$ for $j\ge1$.
For $\bm{v}\in D_j$ the minimum above is at most
$2\norm{\bm{v}}/r_j$ and $\epsilon+\norm{\bm{v}}\le2r_j$.
The bound is uniform in $\bm v$, since we integrate only over $\bm Z$
with $\bm v$ fixed. Taking $\bm{x}=\bm{S}_{k-1}$ and $\bm{U}=\bm{U}_k$ gives
\[
 |R_{F_k}(\bm{S}_{k-1},\bm{v})|
 \lesssim \norm{\bm{v}}(\bm{v}\T\bm{U}_k^{-1}\bm{v})
 \sum_{j\ge0}\ind\{\bm{v}\in D_j\}
 \frac{LK_k(2r_j)+n^{-10}}{r_j}.
\]
The quantities $K_k(2r_j)$ are $\F_{k-1}$-measurable. Dropping the
indicators, it remains to bound the conditional expectation of the
factor preceding the sum. For $\bm{\xi}_k$, \eqref{eq:norm} gives
\[
 \E_{k-1}[\norm{\bm{\xi}_k}\bm{\xi}_k\T\bm{U}_k^{-1}\bm{\xi}_k]
 \le b\tr(\bm{U}_k^{-1}\bm{C}_k)=bw_k.
\]
For $\bm{\zeta}_k$, put
$\bm{H}=\bm{C}_k^{1/2}\bm{U}_k^{-1}\bm{C}_k^{1/2}$.
By Cauchy--Schwarz and the second moment formula for a Gaussian
quadratic form,
\[
 \E_{k-1}[\norm{\bm{\zeta}_k}\bm{\zeta}_k\T\bm{U}_k^{-1}\bm{\zeta}_k]
 \le\sqrt{\tr(\bm{C}_k)}
 \sqrt{(\tr\bm{H})^2+2\tr(\bm{H}^2)}
 \le\sqrt3\,bw_k .
\]
This proves \eqref{eq:local}.
\end{proof}

\subsection{Completion of the proof}
Let
\[
 \mathcal E_\epsilon=\sup_{\tau,A}
 \left|\E h_{A,\epsilon}(\bm{W}_\tau+b\bm{Z}'')
 -\E h_{A,\epsilon}(\sqrt{1+b^2}\bm{Z})\right|,
\]
where $A$ ranges over closed convex sets. By Gaussian convolution,
\[
 \E h(\bm{W}_\tau+b\bm{Z}'')=\E F_\tau(\bm{S}_\tau),\qquad
 F_{k-1}(\bm{S}_{k-1})=\E_{k-1} F_k(\bm{S}_{k-1}+\bm{\zeta}_k).
\]
Since $\{k\le\tau\}\in\F_{k-1}$, telescoping gives
\begin{align*}
 &\E F_\tau(\bm{S}_\tau)-F_0(\bm{0})\\
 &\quad=\sum_{k=1}^n\E\left[\ind\{k\le\tau\}
 \E_{k-1}\{F_k(\bm{S}_{k-1}+\bm{\xi}_k)
           -F_k(\bm{S}_{k-1}+\bm{\zeta}_k)\}\right].
\end{align*}
The linear and quadratic terms cancel conditionally. Applying
Lemma~\ref{lem:local}, followed by Lemmas~\ref{lem:sum}
and~\ref{lem:boundary}, yields
\begin{align}
 \mathcal E_\epsilon
 &\lesssim b\sum_{j\ge0}\frac{1}{r_j}
 \E\sum_{k=1}^n w_k\{LK_k(2r_j)+n^{-10}\}\notag\\
 &\lesssim bdL^2\sum_{j\ge0}
 \frac{\min\{1,d^{1/4}r_j\}+\Delta+n^{-10}}{r_j}\notag\\
 &\lesssim bd^{5/4}L^3+\frac{bdL^2}{\epsilon}(\Delta+n^{-10}).
 \label{eq:rec}
\end{align}
Indeed, $\sum_jr_j^{-1}=2/\epsilon$, and since
$\epsilon\ge n^{-1/2}$, there are at most $CL$ indices with
$r_j\le1$. The sum of $r_j^{-1}$ over the remaining indices is at
most two.

To remove the smoothing, let $p=\Prb(b\norm{\bm{Z}''}>\epsilon)
\le n^{-10}$. For closed convex $A$,
\begin{align*}
 \Prb(\bm{W}_\tau\in A)
 &\le \E h_{A^\epsilon,\epsilon}(\bm{W}_\tau+b\bm{Z}'')+p\\
 &\le \Prb(\bm{Z}\in A^{3\epsilon})+\mathcal E_\epsilon+2p,
\end{align*}
where we used $\sqrt{1+b^2}\bm{Z}\overset{d}{=}\bm{Z}+b\bm{Z}''$.
For the reverse inequality let
$B=\{\bm{x}:\dist(\bm{x},A^c)\ge 3\epsilon\}$, a closed convex set.
Then
\[
 \Prb(\bm{Z}\in A^{-4\epsilon})
 \le \E h_{B,\epsilon}(\bm{Z}+b\bm{Z}'')+p
 \le \Prb(\bm{W}_\tau\in A)+\mathcal E_\epsilon+2p .
\]
The inequality also holds if $B$ is empty. Thus \eqref{eq:anti} and
\eqref{eq:rec} imply
\[
 \Delta\le C_1(d^{1/4}\epsilon+bd^{5/4}L^3+n^{-10})
 +C_2\frac{bdL^2}{\epsilon}(\Delta+n^{-10}).
\]
Take $\epsilon=KbdL^2$ with $K\ge\max\{2C_2,2c_0,1\}$. This ensures
the lower bound in \eqref{eq:eps}. If $\epsilon>1$, the theorem
follows from $\dc\le1$. Otherwise, absorbing $\Delta/2$ on the left
gives $\Delta\lesssim bd^{5/4}L^3$. Taking $\tau=n$ proves
Theorem~\ref{th:main}. \hfill$\square$

\section{Proof of Proposition~\ref{pr:ex}}
Write $n=2m$, $t=m^{1/3}$ and $a=(2-t^2/m)^{1/2}$. Let
$\varepsilon_1,\ldots,\varepsilon_m,\eta_1,\ldots,\eta_{2m}$ be
independent Rademacher variables. For $1\le k\le m$, set
$\bm{X}_k=(a\varepsilon_k,\eta_k)\T$ and define
\[
 U=a\sum_{k=1}^m\varepsilon_k,\qquad E=\{t\le |U|\le2t\}.
\]
For $m<k\le2m$, set $\bm{X}_k=(Y_k,\eta_k)\T$. Given the first $m$
vectors, draw the $Y_k$ independently of one another and of the
remaining signs. On $E$, put $p=t^2/(mU^2)$ and take
\[
 Y_k=\begin{cases}
 U &\text{with probability }p/2,\\
 -U &\text{with probability }p/2,\\
 0 &\text{with probability }1-p .
 \end{cases}
\]
On $E^c$, take $Y_k=\pm t/\sqrt m$ with equal probabilities.
With respect to the natural filtration the vectors are martingale
differences. In the second half $\E_{k-1}Y_k^2=t^2/m$ in both cases.
Consequently,
\[
 \sum_{k=1}^{2m}\bm{V}_k
 =m\bm{\mathrm{diag}}(a^2,1)
 +m\bm{\mathrm{diag}}(t^2/m,1)=2m\bm{I}_2 .
\]
On $E$, $\E_{k-1}|Y_k|^3=t^2|U|/m\le2$ and on $E^c$ this moment
is $t^3/m^{3/2}\le1$. Thus the conditional third moments of the
norms are uniformly bounded, whereas the conditional second moments
are at least one. This proves \eqref{eq:weak}. In contrast, on $E$
the ratio in \eqref{eq:m} in the first coordinate is at least $|U|$.

By the univariate Berry--Esseen inequality,
\[
 \Prb(E)=2\{\Phi(2t/(a\sqrt m))-\Phi(t/(a\sqrt m))\}
 +O(m^{-1/2})\asymp m^{-1/6},
\]
where $\Phi$ is the standard normal distribution function. On $E$,
$1/(4m)\le p\le1/m$. The conditional probability that exactly one
$Y_k$ equals $-U$ and all the others vanish is
$mp(1-p)^{m-1}/2$, bounded below by a positive universal constant.
On this event the first coordinate of the sum is zero. The line
$\{\bm{x}\in\R^2:x_1=0\}$ is convex and has zero standard Gaussian
measure, proving the claim. \hfill$\square$

\begin{remark}\label{rem:moment}
Let $M_*$ be the least constant in \eqref{eq:m} for the sequence in
Proposition~\ref{pr:ex}. On $E$, for $m<k\le 2m$,
\[
 M_*\ge
 \frac{\E_{k-1}[\norm{\bm X_k}Y_k^2]}{\E_{k-1}Y_k^2}
 =\sqrt{1+U^2}\ge t.
\]
Since $\norm{\bm X_k}\le\sqrt{1+4t^2}$ for all $k$, we have
$M_*\asymp n^{1/3}$. Thus for any fixed $\delta>0$ and $q\ge0$,
\[
 \frac{M_*^{1-\delta}\log^q(en)}{\sqrt n}
 =o(n^{-1/6}).
\]
By Proposition~\ref{pr:ex}, no uniform bound of this order holds under
Assumptions~\ref{as:q} and~\ref{as:m}, even for $d=2$.
\end{remark}

\section*{Acknowledgement}

The author formulated the research problem and developed the initial approach based on a recursive Gaussian approximation argument. OpenAI's ChatGPT was used extensively in the development of this work. In particular, it proposed several key technical arguments, developed the proof of the main theorem, constructed the counterexample, and prepared the initial draft of the manuscript. OpenAI's Codex and Anthropic's Claude were subsequently used to assist in a separate technical review of the proofs. The author has independently verified all mathematical arguments and takes full responsibility for the correctness, originality, and presentation of the manuscript.

\bibliographystyle{abbrv}
\bibliography{main.bib}
\end{document}